\documentclass[12pt]{amsart}

\makeatletter
\usepackage[letterpaper,margin=1in]{geometry}
\usepackage{mathtools,xcolor}
\usepackage{amsmath, amssymb, amsfonts, amstext, amsthm}

\def\makeCal#1{\expandafter\def\csname c#1\endcsname{\mathcal{#1}}}
\def\makeBB#1{\expandafter\def\csname #1#1\endcsname{\mathbb{#1}}}
\def\makeFrak#1{\expandafter\def\csname f#1\endcsname{\mathfrak{#1}}}
\def\makeRM#1{\expandafter\def\csname r#1\endcsname{\mathrm{#1}}}

\count@=0
\loop
\advance\count@ 1
\edef\y{\@Alph\count@}\expandafter\makeCal\y
\expandafter\makeBB\y
\expandafter\makeFrak\y
\expandafter\makeRM\y
\ifnum\count@<26
\repeat

\usepackage{hyperref} 
\usepackage{cleveref}

\theoremstyle{plain}
\newtheorem{thm}{Theorem}
\crefname{thm}{theorem}{theorems}
\newtheorem{cor}[thm]{Corollary}
\crefname{cor}{corollary}{corollaries}
\newtheorem{lem}[thm]{Lemma}
\crefname{lem}{lemma}{lemmas}

\crefname{claim}{claim}{claims}

\crefname{conj}{conjecture}{conjectures}

\crefname{prop}{proposition}{propositions}

\theoremstyle{definition}
\newtheorem{rem}[thm]{Remark}
\crefname{rem}{remark}{remarks}

\crefname{defn}{definition}{definitions}

\newcommand\ep{\varepsilon}
\newcommand\de{\delta}
\newcommand\wtF{F^{\mathrm{adj}}}

\newcommand\chars[2]{\left[\begin{matrix} #1\\ #2\end{matrix}\right]}

\DeclareMathOperator{\GL}{GL}

\DeclareMathOperator{\Sp}{Sp}

\DeclareMathOperator{\Sym}{Sym}

\DeclareMathOperator{\codim}{codim}
\DeclareMathOperator{\grad}{grad}

\author{Samuel Grushevsky}
\address{Department of Mathematics and Simons Center for Geometry and Physics, Stony Brook University, Stony Brook, NY 11794-3651}
\email{samuel.grushevsky@stonybrook.edu}

\author{Klaus Hulek}
\address{Leibniz University Hannover, Institut f\"ur algebraische Geometrie, 
Welfengarten 1, 30167 Hannover, Germany}
\email{hulek@math.uni-hannover.de}
\date{}
\title{Boundaries of subvarieties of $\cA_g$, and vanishing theta gradient loci}

\begin{document}
\begin{abstract}
We prove that any Hodge generic subvariety $Y\subset\cA_g$ satisfies $\dim Y\le g+\dim\partial Y^*$, where $\partial Y^*$ is its boundary in the Satake compactification $\cA_g^*$. In particular, since for $g\ge 3$ all largest-dimensional proper Shimura subvarieties of $\cA_g$ are Hecke translates of $\cA_1\times\cA_{g-1}$, and have codimension $g-1$, it follows that any other codimension $g-1$ subvariety $Y\subset\cA_g$ is Hodge-generic, and thus $\partial Y^*$ must intersect the largest boundary stratum $\cA_{g-1}\subset\cA_g^*$, or must contain all of $\cA_{g-2}^*\subset\partial\cA_g^*$. We use this to prove the conjecture of Salvati Manni and the first author \cite[Conj.~1]{GSMhighmult} that every irreducible component of the locus of ppav with a vanishing odd theta gradient has codimension equal to $g$ (and not less), and our stronger version \cite[Conj.~3.2]{GHclass} including the statement that this locus is reduced. Throughout we work over the field of complex numbers.
\end{abstract}
\maketitle

\section{Introduction}
We consider the moduli space $\cA_g$ of principally polarized abelian varieties (ppav), and denote the Satake(-Baily-Borel) compactification by $\cA_g^*=\cA_g\sqcup\cA_{g-1}\sqcup\dots\sqcup\cA_0$. Its boundary is  $\partial \cA_g^*=\cA_{g-1}^*= \cA_{g-1}\sqcup\dots\sqcup\cA_0$.
Let $Y\subset\cA_g$ be an irreducible subvariety and $Y^*$ its closure in  $\cA_g^*$. The motivating question for this paper is the following:  what can we say about the stratification of the boundary $\partial Y^*\coloneqq Y^*\cap\partial\cA_g^*$ of $Y$?  

We will also work with the perfect cone toroidal compactification $\overline{\cA}_g$, recalling that, as every toroidal compactification, it admits a blowdown morphism $\pi:\overline{\cA}_g\to\cA_g^*$.
The pullback of the stratification of $\cA_g^*$ induces a boundary stratification  $\beta_i\coloneqq \pi^{-1}(\cA_{g-i})$ of $\overline{\cA}_g$. 
A special feature of the perfect cone compactification is the property that $\codim \beta_i=i$.  
We also recall that geometrically $\beta_1=\cX_{g-1}/\pm 1$ is the universal family of Kummer varieties, and that $\cA_g'\coloneqq \cA_g\sqcup \beta_1$ is sometimes called Mumford's partial toroidal compactification
(which is in fact contained in every toroidal compactification).  We will denote the closure of $Y$ in $\overline{\cA}_g$ by $\overline{Y}$ and its boundary by   $\partial \overline{Y}$, and similarly denote the partial compactification of $Y$ in $\cA_g'$ by $Y'$, and its boundary by $\partial Y'$. 
 
A ppav $(A,\Theta)\in\cA_g$ is called Hodge generic if it is not contained in any proper Shimura subvariety $S\subsetneq\cA_g$; this is equivalent to the maximality of the Mumford-Tate group. A subvariety $Y\subseteq\cA_g$ is called Hodge generic if its very general point is; this is equivalent to $Y$ not being contained in any proper Shimura subvariety of $\cA_g$. 

One main result \cite[Thm.~A]{GMSMT} of the paper of the first author with Mondello, Salvati Manni, and Tsimerman is that any {\em compact} Hodge generic subvariety of $\cA_g$ has dimension at most $g-1$. In this paper we first obtain an easy, but surprisingly useful extension of this to higher-dimensional {\em non}-compact subvarieties of $\cA_g$, simply by taking suitable compact sections. To formulate this, we use the standard convention $\dim\varnothing=-1$. Clearly $\partial Y^*$ can have several components and, as usual, we define the dimension $\dim\partial Y^*$ as the maximum of the dimensions of its components.

\begin{thm}\label{thm:main}
For any irreducible Hodge generic subvariety $Y\subset\cA_g$, the following holds:
\begin{equation}
 \dim Y\le g+\dim\partial Y^*.
\end{equation}
\end{thm}

One particularly useful consequence is
\begin{cor}\label{cor:main}
For any irreducible Hodge generic subvariety $Y\subset\cA_g$, if $\partial Y^*\subseteq\cA_k^*\subset\partial\cA_g^*$ for some $0\le k<g$, then
\begin{equation}\label{eq:boundary-depth}
 \dim Y\,\le\, g+\dim\cA_k^*\,=\, g+ \frac{k(k+1)}2\,,
\end{equation}
and, moreover, if equality holds, then $\partial Y^*=\cA_k^*$.
\end{cor}
%\begin{rem}
%We notice that this result is in some sense optimal. For example, there exists a Hodge generic fourfold $X_4\subset\cA_3$ with $\partial X_4^*=\cA_1^*$, and a Hodge generic threefold $X_3\subset\cA_3$ with $\partial X_3^*=\cA_0^*=\cA_0$, both of which attain the bound \eqref{eq:boundary-depth}. The constructions are given in \Cref{rem:example}.
%\end{rem}

One particular application of the above setup is to the loci of ppav with a vanishing theta gradient studied in \cite{GSMhighmult,GHsemi,GHclass}. Indeed, these loci and these partial results were the motivation for this paper.

We denote the Siegel upper half space by $\HH_g$, and consider the finite index theta level  subgroup $\Gamma_g(4,8)\subsetneq\Sp(2g,\ZZ)$ (see \cite[p. 177]{Igusabook} for a precise definition). This is a normal subgroup and 
defines the modular variety  
$\cA_g(4,8)\coloneqq \HH_g/\Gamma_g(4,8)$.
We further denote by $m=\chars\ep\de$, with $\ep,\de\in(\ZZ/2\ZZ)^g$ a theta characteristic. We call a theta characteristic \em{even} or \em{odd} depending on whether the scalar product $\ep^t \delta$ is even or odd. For any odd theta characteristic consider the {\em vanishing theta gradient locus} in $\HH_g$ given by
$$
  F_m(\tau)\coloneqq \grad_z\theta_m(\tau,z)|_{z=0};\qquad  \widetilde Z_m
 \coloneqq \{\tau\in\HH_g\colon F_m(\tau)=0\}.
$$
Since $F_m$ are vector-valued modular forms with respect to $\Gamma_g(4,8)$, which acts freely on $\HH_g$, 
it follows that the vanishing theta gradient locus is well-defined as $Z_m(4,8)\subset\cA_g(4,8)$ or as $Z_m(8)\subset\cA_g(8)$ on the bigger cover. Moreover, the action of the full level two congruence subgroup $\Gamma_g(2)\supset \Gamma_g(4,8)$ additionally multiplies each theta gradient by certain 8'th roots of unity (while the action of the full modular group $\Sp(2g,\ZZ)$ also permutes them), and thus $Z_m(4,8)$ descends to a well-defined scheme
$$
 Z_m\subsetneq\cA_g(2)
$$
where $\cA_g(2)\coloneqq\HH_g/\Gamma_g(2)$, and this is the level cover on which we mostly work; here, for reducedness questions, we explicitly take the scheme-theoretic image of $Z_m(8)$ under the finite covering map $\cA_g(8)\to\cA_g(2)$. Following \cite{GHclass}, we denote $I^{(g)}\subsetneq\cA_g$ the locus of ppav whose theta divisor is singular at an odd two-torsion point; it is the scheme-theoretic image of any locus $Z_m\subset\cA_g(2)$ (which are all permuted by the action of the finite Galois group  $\Sp(2g,\ZZ)/\Gamma_g(2)$ of the finite cover $\cA_g(2) \to  \cA_g$). The above results allow us to resolve \cite[Conj.~1]{GSMhighmult} on the vanishing theta gradient loci:

\begin{thm}\label{thm:codimension}
For any genus $g\ge 3$, the locus $I^{(g)}\subsetneq\cA_g$ is of pure codimension $g$.
\end{thm}
As $\widetilde Z_m$ is locally given by the vanishing of the theta gradient, which is $g$ equations, the above theorem follows by carefully applying \Cref{cor:main} to rule out components of codimension strictly less than $g$, by showing that every irreducible component of $I^{(g)}$ has to intersect the boundary of the partial compactification. Then the degeneration analysis suffices to determine the codimension, as was already pointed out in \cite{GSMhighmult}. In \cite{GMSM} an alternative approach to \Cref{thm:codimension} is given, which uses the strength of the Ax-Schanuel and Ax-Lindemann machinery.

It turns out that dealing with components of $Z_m$ (or any subvarieties of $\cA_g$) of codimension precisely $g$ is much harder than with subvarieties of codimension strictly less than $g$. By going deeper into the boundary, and working out degenerations in more detail, we also prove reducedness of the vanishing theta gradient locus conjectured in \cite[Conj.~3.2]{GHclass}.

\begin{thm}\label{thm:reduced}
For any genus, the analytic subspace $\widetilde Z_m\subset\HH_g$ cut out by the entries of the theta gradient $F_m$ is reduced. Consequently, the locus $I^{(g)} \subset \cA_g$, with its scheme-theoretic image structure, as the image of $\widetilde Z_m(8)\subset\cA_g(8)$ for any fixed $m$, is reduced.
\end{thm}

In \cite[Thm.~13]{GSMhighmult} the first author and Salvati Manni proved, by induction in $g$, that \Cref{thm:codimension} would hold provided that the closure of any irreducible component $Z$ of $I^{(g)}$ (which was denoted $\partial\theta_{null}$ in that paper) meets the partial toroidal boundary $\beta_1=\partial \cA_g'$, i.e.~if we knew that $\partial Z^*\cap\cA_{g-1}\ne\varnothing$. The proof of this statement used the Fourier-Jacobi expansion of theta gradients on $\beta_1$, given (correctly) in \cite[Prop.~12]{GSMhighmult}. However, in \cite{GHclass} we made a mistake in identifying these expansions of theta gradients with gradients of the theta functions that define polarization on semi-abelic degenerations of abelian varieties. This mistake was pointed out to us, and this is what got the current project started. We will address the class computations separately in the erratum \cite{GHerr}.

Still, to prove \Cref{thm:codimension} it suffices to show that $\partial Z^*\cap\cA_{g-1}\ne\varnothing$ for any irreducible component $Z$ of $I^{(g)}$, and for this we will use \Cref{thm:main}, together with checking that any component of the intersection $\overline Z\cap\beta_2$ whose image has codimension at most one in $\cA_{g-2}$ does not lie in $\partial \overline{I^{(g)}}$. \Cref{lem:notallrank2} provides this bounds and completes the proof that the closure of every irreducible component $Z$ meets the partial boundary. The proof of reducedness in \Cref{thm:reduced} then only uses the partial boundary.

Such computations (and more) were done in \cite{GHsemi}, with the same mistake in identifying gradients of semi-abelic theta functions, and we correct this here. To this end, we develop a general approach to describing the limits of the theta function and its gradietn on any boundary stratum of the perfect cone toroidal compactification associated to a basic cone of the perfect fan, unifying the computations of  \cite[\S\S5--6]{GHsemi} and \cite[(7)--(10)]{GHclass}. Note, moreover, that a basic cone may not be matroidal, and in that case we do not have the interpretation of the corresponding stratum as the moduli functor for some type of semi-abelic varieties. 

Throughout the paper we will be working over the complex numbers $\CC$.

\subsection*{AI Usage}
The first author made numerous attempts over the years to develop an analytic approach to various questions on the singularities of the theta divisors (the dimensions of the Andreotti-Mayer loci, multiplicity of the theta divisor, dimensions of the vanishing theta gradient loci). While these attempts did not culminate in successfully resolving the desired conjectures, he then suggested many of those approaches to AI, as well as the consideration that potential non-reducedness should be strongly related to the codimension questions. The AI then observed that \Cref{thm:main} held. At this time we were working on producing the erratum \cite{GHerr} to fix the mistake in \cite{GHclass}, and were reminded that knowing that every irreducible component of $I^{(g)}$ intersected the boundary of the partial toroidal compactification sufficed to prove \Cref{thm:codimension}, by \cite[Thm.~13]{GSMhighmult}, so we proved \Cref{thm:codimension}. We then further worked on \Cref{thm:reduced} and obtained by hand an argument using the methods of \cite{GHclass}, but this was then streamlined by using the general way given by \eqref{eq:thetaexpansion} to package the Fourier-Jacobi expansion for basic cones, and to compute its boundary restriction \eqref{eq:leading}, suggested by AI. The entire text was written by the human authors and at the last step we used AI to check for mistakes and typos, which we corrected by hand. The first author benefitted from ChatGPT for academic researchers subscription provided by OpenAI.

\subsection*{Acknowledgements} The second author is partially supported by grant DFG Hu 337/8-1. He is also grateful to ICERM at Brown University 
for hospitality and providing excellent working conditions during a stay in the framework of the program {\em Computations on K3 Surfaces and Related Varieties}. Part of the work on this paper was done at ICERM. The first author is grateful to Gabriele Mondello and Riccardo Salvati Manni for stimulating related discussions and collaboration on \cite{GMSM}. 

\section{The bound for the dimension of the boundary}\label{sec:boundary}
To prove our first result, we apply \cite[Thm.~A]{GMSMT} to compact Hodge generic subvarieties of $Y$, which is an idea that was hinted at in \cite[Rem.~1.3]{GMSMT}.

\begin{proof}[Proof of \Cref{thm:main}]
The case of $\partial Y^*=\varnothing$, that is of $Y$ compact, is precisely \cite[Thm.~A]{GMSMT}. Otherwise choose a Hodge generic point~$p\in Y$. Let $d\coloneqq \dim \partial Y^*$ be the dimension of the Satake boundary. Take a sufficiently positive embedding $\cA_g^*\subset\PP^N$, and as used in \cite[Rem.~1.3]{GMSMT}, consider sufficiently ample very general hypersurfaces $H_1,\dots,H_{d+1}\subset\PP^N$ containing $p$. Then by generality, for any $i$, the intersection $\partial Y^*\cap H_1\cap\dots\cap H_i$ has dimension $d-i$, and in particular $\partial Y^*\cap H_1\cap\dots \cap H_{d+1}=\varnothing$. Let then $X$ be the irreducible component of $Y\cap H_1\cap\dots\cap H_{d+1}$ containing~$p$. Then $X$ is Hodge generic since it contains~$p$, it has dimension $\dim X=\dim Y-d-1$ for $H_i$ sufficiently general, and 
finally $X$ is compact since $\partial X^*=\varnothing$. But by \cite[Thm.~A]{GMSMT} this implies
$$
 \hskip3cm\dim Y=\dim X+(d+1)\le (g-1)+d+1=g+\dim\partial Y^*.\hskip3cm\qedhere
$$
\end{proof}
\Cref{cor:main} follows from this immediately, including the equality case.

\section{The dimension of the vanishing theta gradient locus}\label{sec:gradients}
In this section, we will prove \Cref{thm:codimension} by induction, modulo various statements on local expansions of the theta gradient near the boundary of the partial compactification and of the torus rank two standard cone, some of which already appear in \cite{GHclass} and \cite{GHsemi}, and which we will rederive and correct below (and also in \cite{GHerr}).
\begin{proof}[Proof of \Cref{thm:codimension}]
We proceed by induction on $g$, noticing that $I^{(1)}$ and $I^{(2)}$ are empty, while $I^{(3)}=\Sym^3\cA_1\subsetneq\cA_3$ has codimension 3 (as recalled in \cite{GHclass}). Since $I^{(g)}$ is given by the gradient vanishing, which is $g$ conditions, each irreducible component of $Z_m(8)$ has codimension at most $g$; since the map $\cA_g(8)\to\cA_g$, the same is true for every irreducible component of $I^{(g)}$.

Our proof will rest on the following
\begin{lem}\label{lem:rank-one-access}
For any irreducible component $Z\subseteq I^{(g)}$, $\partial Z^*\cap \cA_{g-1}\ne\varnothing$ in the Satake compactification, which means that the boundary $\partial Z'=Z'\cap\partial\cA_g'\ne\varnothing$ in the partial toroidal compactification.
\end{lem}

Given the lemma, the theorem follows very quickly, essentially as already pointed out in \cite{GSMhighmult}, but we recall this also in preparation for the proof of \Cref{thm:reduced}. Indeed, since $\partial Z'=Z'\cap\partial\cA_g'$ is an intersection with a divisor $\partial\cA_g'\subset\cA_g'$, by the induction hypothesis, and by \Cref{lem:nodeform} we obtain
$$
\hskip3cm\dim\partial Z'=\dim Z-1\le\frac{g(g-1)}2-1.\hskip3cm\qedhere
$$
\end{proof}
It remains to prove the key lemma about non-empty intersections with partial toroidal boundary.
\begin{proof}[Proof of \Cref{lem:rank-one-access}]
As the statement is vacuous for $g=1,2$, we assume $g\ge 3$ throughout.
Let then $S\subseteq\cA_g$ be the minimal Shimura subvariety containing $Z$. Since $\dim Z\ge g(g-1)/2$, it follows by \cite[Thm.~B and Thm.~2.14]{GMSMT} that $S$ must be non-compact (and possibly equal to $\cA_g$ itself).

If the rational symplectic representation of $S$ is decomposable in the sense of \cite[Def.~3.1]{GMSMT}, then, after a Hecke correspondence and a finite cover, $Z$ lies in $\cA_a\times\cA_{g-a}$ with $a(g-a)\le g$. If the codimension of $Z\subset\cA_g$ is strictly less than $g$, then up to Hecke correspondence it must be equal to $\cA_1\times\cA_{g-1}$. Otherwise, if the codimension of $Z$ is equal to $g$, then for $g=4$ it could be equal to a Hecke translate of $\cA_2\times\cA_2$, or otherwise it must be a divisor in $\cA_1\times\cA_{g-1}$. In the latter case, if the projection to $\cA_1$ is non-constant, we have a torus rank one degeneration from $\{i\infty\}\times\cA_{g-1}$. Otherwise we must have $Z=\{E\}\times\cA_{g-1}$, which also has a torus rank one degeneration.

If the rational symplectic representation of $S$ is indecomposable and $\partial Z' =\varnothing$, then $\partial Z^*\subseteq\cA_{g-2}^*$ (and is still non-empty as $\dim Z$ is larger than the maximum for compact subvarieties). If $Z$ is Hodge generic in $\cA_g$, \Cref{thm:main} gives
\begin{equation}\label{eq:relative-boundary-dimension}
 \dim\partial Z^*\ge\dim Z-g\ge \frac{(g-2)(g-1)}2-1.
\end{equation}
The same inequality holds when $S\subsetneq\cA_g$, as $S$ is then also noncompact, and the same argument as in the proof of \Cref{thm:main} gives a proper compact subvariety of $S$, passing through a point of $S$ that is Hodge generic in $S$, and has dimension $\dim Z-\dim\partial Z^*-1$. This dimension is at most $g-1$ by \cite[Thm.~4.5]{GMSMT}, proving \eqref{eq:relative-boundary-dimension} in this case as well.

Since for $g>3$ by \eqref{eq:relative-boundary-dimension} we have $\dim\partial Z^*\ge \dim\cA_{g-2}-1>\dim\cA_{g-3}$,  it follows that $\partial Z^*\cap(\cA_{g-1}\sqcup\cA_{g-2})\ne\varnothing$. But then if $\partial Z'=\varnothing$, we must have $\partial Z^*\cap\cA_{g-2}\ne\varnothing$, and thus also $\partial\overline Z\cap\beta_2\ne\varnothing$, and as this part of the 
toroidal compactification is (stack) smooth, it then follows that $\dim(\partial\overline Z\cap\beta_2)=\dim Z-1$. We will show in \Cref{lem:notallrank2} that $\dim(\partial\overline Z\cap\beta_2)\le g(g+1)/2-g-2\le\dim Z-2$, which finally yields a contradiction.
\end{proof}
We note that in \cite{GMSM} a different proof of \Cref{thm:codimension} is obtained, using the powerful machinery of weakly special varieties. The details of maximal-dimensional special subvarieties of $\cA_g$ are also further discussed there.

\section{Fourier--Jacobi expansion of theta functions for a general basic cone}\label{sec:fourier-jacobi}
To prepare for the proof of \Cref{thm:reduced}, and of \Cref{lem:notallrank2} needed to complete the proof of \Cref{thm:codimension} above, we need to set up the machinery to study degenerations of theta gradients deeper into the boundary of $\overline{\cA}_g$. In \cite{GHsemi} we computed theta functions and their gradients (with the mistake discussed below in \Cref{rem:error}) for matroidal boundary strata of codimension up to 5 in $\overline{\cA}_5$. We recall from \cite{MeloViviani} that matroidal cones are exactly those cones which belong to both the perfect cone and the second Voronoi decomposition. For this locus we also have Alexeev's modular interpretation
in terms of semi-abelic varieties \cite{Alexeev02}. Our computations yielded further geometric insights for the geometry of the universal family of semi-abelic varieties. There is, however, one non-matroidal cone that corresponds to a boundary stratum of codimension 5 in the perfect cone decomposition. This cone was missed in \cite{GHsemi}, as pointed out in \cite{GHSurvey}, and will play no role for the current manuscript. To motivate the general formulae, we first analyze the behavior of theta gradients on the partial toroidal boundary $\beta_1=\partial\cA_g'$, as discussed in \cite{GSMhighmult} and (partly wrongly) in \cite{GHclass}, and recast it in the language that will allow a full generalization to all basic cones.

\smallskip
We now compute the Fourier expansion of the theta gradients $F_m$ at the boundary of the partial toroidal compactification. As $F_m$ are vector-valued modular forms for $\Gamma_g(4,8)$, their zero loci are well-defined on the level cover $\cA_g(4,8)$ and also on the full level cover $\cA_g(8)\to\cA_g(4,8)$. As discussed in detail in \cite{GHsemi,GHclass}, the group $\Sp(2g,\ZZ)/\Gamma_g(4,8)$ acts transitively on the set of irreducible boundary components of $\partial\cA_g'(4,8)$, and also on the set of gradients $F_m$, but not on both simultaneously. Thus instead of studying every theta gradient on every irreducible boundary component, it is sufficient to study every theta gradient on one chosen boundary component, which is given as an explicit limit of degenerations in $\HH_g$. Explicitly, we write
\[
 \tau=\begin{pmatrix}\omega&b^t\\ b&\tau'\end{pmatrix}, \qquad q_8\coloneqq e^{2\pi i\,\omega/8},\qquad
 m=\begin{bmatrix}\ep_1&\ep'\\  \de_1&\de'\end{bmatrix}, \qquad m'\coloneqq\begin{bmatrix}\ep'\\\de'\end{bmatrix}.
\] 

Here we follow standard notation, namely $\omega \in \HH_1$, $b \in \CC^{g-1}$, $\tau' \in \HH_{g-1}$, $\ep_1,\de_1 \in \{0,1\}$ and $\ep',\de'\in \{0,1\}^{g-1}$. We distinguish the cases $\ep_1=0$ and $\ep_1=1$. For $\ep_1=1$ we notice that
\begin{equation}\label{eq:rank-one-epsilon-one}
 F_m=2e^{\pi i\de_1/2}q_8 \Big(\pi i\theta_{m'}(\tau',b/2), \grad\theta_{m'}(\tau',b/2)\Big)+O(q_8^9),
\end{equation}
and thus, in particular, the gradient vanishes identically to order 1 (in the coordinate $q_8$) along the corresponding irreducible component of the boundary $\partial\cA_g'(4,8)$ or of $\cA_g'(8)$ (while the coordinate normal to the corresponding component of the boundary of $\partial\cA_g'(2)$ would be $q_8^4$, as the map $\cA_g'(8)\to\cA_g'(2)$ branches to order 4 along the boundary).

For $\ep_1=0$, as in \cite[Formulae (7),(8)]{GHclass}, we compute
\begin{equation}\label{eq:rank1}
 F_{m}=\left(q_8^4\bigl(c\,\theta_{m'}(\tau',b)+O(q_8^{12})\bigr), \grad\theta_{m'}(\tau',0)+O(q_8^4)\right),\quad c\ne0.
\end{equation}   
In this case the condition $\grad\theta_{m'}(\tau',0)=0$ gives $g-1$ conditions on $\tau'$, thus a locus of expected codimension $g-1$ in $\beta_1$, 
which is an expected codimension $g$ in $\cA_g'$ (and we will prove \Cref{thm:codimension} inductively showing that this is actual codimension). Indeed, in view of the appearance of $q_8^4$ in the formula for the first coordinate of $F_m$ we get no further condition from that one equation, but dividing the first entry of $F_m$ by $q_8^4$ gives one additional condition on the closure of $Z_m$.

In \cite{GHclass} we introduced what we will now call the {\em adjusted theta gradient}
\begin{equation}
 \wtF_m\coloneqq  q_8^{-\ep_1}F_m,
\end{equation}
\begin{rem}\label{rem:error}
Our argument in \cite[\S4, p.~137]{GHclass} (and previously in \cite[Prop.~12]{GSMhighmult}) proceeded by computing the Fourier-Jacobi expansion of the theta function and the gradient of the semi-abelic theta divisor $T$, as given (correctly) in \cite[Eq.~(4)]{GHsemi}. The subtle error in \cite{GHclass} is that in a family of ppav degenerating to a semi-abelic variety of torus rank one, we note that the coordinates $(z_1,\dots,z_g)$ in the family tend to $(x,z)=(e^{2\pi i\,z_1},z_2,\dots,z_g)$, and thus $\partial_{z_1}$ tends to $2\pi i\, x\partial_x$, and not just $\partial_x$ (as was claimed in \cite{GHclass}). In particular, the limit of the gradient includes a coordinate that is $2\pi i\, x\partial_xT(z,x)=2\pi i\,x\theta(\tau',z+b)$, which automatically vanishes for $x=0$, on the gluing locus of the semi-abelic variety. This corresponds to the factor $q_8^4$ in the formulas above, and leads to our mistake in \cite[Lem.~3.1]{GHsemi} in comparing the derivatives of the Fourier-Jacobi expansion of $\theta$ and of the semi-abelic theta function~$T$.
\end{rem}

\medskip
We now generalize \eqref{eq:rank1} and the setup in \cite{GHsemi} to all basic cones, where we recall that a rational polyhedral cone in a vector space $\RR^n=\ZZ^n\otimes_\ZZ\RR$ is called basic if the minimal generators of its support rays that lie in $\ZZ^n$ can be completed to a $\ZZ$-basis of $\ZZ^n$. Our cones are in the space of quadratic forms, which we think of as symmetric matrices, so we work in $\RR^{g(g+1)/2}=\Sym^2(\ZZ^g)\otimes_\ZZ\RR$. The toroidal compactification is smooth (as a stack) at  points in the boundary strata that correspond to basic cones. For this, we work on the principal level cover $\overline{\cA}_g(8)$.

It is well-known that not all cones of the perfect fan decomposition are basic. However, all perfect cones $\sigma$ are generated by rays $\ell_i^2$, $i= 1, \ldots, d$  where the $\ell_i$ are some primitive integral linear forms in the variables $x_1 \ldots, x_g$:
\begin{equation}\label{eq:basiccone}
 \sigma=\langle\ell_1^2,\ldots,\ell_d^2\rangle,  \qquad \ell_i=\sum_{j=1}^g a_i^j x_j, \qquad a_i\in\ZZ^g.
\end{equation}
Any such cone defines an irreducible locally closed stratum $T_\sigma\subset  \overline{\cA}_g$. The dimension of the cone~$\sigma$ is the codimension of the boundary stratum~$T_{\sigma}$. A stratum $T_{\sigma}$ is contained in $\beta_r$ if, modulo the action of $\GL(g,\ZZ)$, all the $\ell_i$ are linear forms in $x_1, \ldots, x_r$, but not in any set of fewer variables; this is to say $a_i^j=0$ for all $j>r$. We then call $r$ the rank of $\sigma$. If $\sigma$ is a matroidal cone, this $r$ is also the torus rank of the associated semi-abelic varieties. We call $\sigma$ a {\em standard} cone if the $\ell_i$ can be completed to  a basis of the module of integral forms in $g$ variables. Up to the action  of $\GL(g,\ZZ)$ we can then assume that 
\[
 \sigma=\langle x_1^2,\ldots, x_r^2\rangle.
\]
Standard cones are in particular basic.

We will next compute the Fourier expansion of the $F_m$  with respect to any basic cone. For this we will consider (covers of) suitable partial compactifications containing $T_{\sigma}$ as a locally closed locus where we can study the vanishing behavior of the extended functions $F_m$ via their Fourier expansions. To this end, generalizing the setup for the partial toroidal boundary, we write the period matrix and characteristic in block form as
\begin{equation}\label{eq:blocks}
 \tau=\begin{pmatrix}\Omega&b\\ b^t&\tau'\end{pmatrix}, \qquad
 m=\chars\ep\de=\chars{\ep_1&\ep'}{\de_1&\de'}, \qquad  m'\coloneqq\chars{\ep'}{\de'},
\end{equation}
where now $\Omega\in\HH_r$, $\tau'\in\HH_{g-r}$, and the matrix $b$ consists of vectors $b_1,\dots,b_r\in\CC^{g-r}$ (which, as in \cite{GHclass}, we think of as extension data defining the semi-abelian variety, so they should be considered as points in 
the abelian variety $A_{\tau'}$), and  $\ep_1,\de_1\in\{0,1\}^r$, $\ep',\de' \in\{0,1\}^{g-r}$.  
The theta function with characteristic $m=[\ep,\de]$ is the Fourier series:
\begin{equation}\label{eq:theta}
 \theta_m(\tau,z) =\sum_{n\in\ZZ^g+\ep/2}   e^{\pi i n^t\tau n+2\pi i\, n^t(z+\de/2)}.
\end{equation}
We now expand this with respect to the blocks of $\tau$, writing $z=(w,z')\in\CC^r\times\CC^{g-r}$ and
\[
 n=(u,v);\qquad u\in\ZZ^r+\ep_1/2,\quad v\in\ZZ^{g-r}+\ep'/2.
\]
Separating the quadratic and linear terms in the exponent in \eqref{eq:theta} gives
\begin{align*}
 (u,v)^t\tau(u,v)+2(u,v)^t\bigl(z+(\de_1,\de')/2\bigr)=&u^t\Omega u+2u^t(w+\de_1/2)\\    &+v^t\tau'v+2v^t(z'+b^tu+\de'/2).
\end{align*}
For $u$ fixed, summing over $v$ gives, from the second line of the above formula, exactly $\theta_{m'}(\tau',z'+b^tu)$, so that we obtain the generalized Fourier-Jacobi expansion
\begin{equation}\label{eq:thetaexpansion}
 \theta_m(\tau,z)=\sum_{u\in\ZZ^r+\ep_1/2}e^{\pi iu^t\Omega u+2\pi iu^t(w+\de_1/2)} \theta_{m'}(\tau',z'+b^tu).
\end{equation}
Differentiating with respect to $w$ multiplies each summand by
$2\pi i\, u$; differentiating with respect to $z'$ differentiates $\theta_{m'}$. Evaluating at $w=z'=0$ therefore gives
\[
 F_m= \sum_{u\in\ZZ^r+\ep_1/2} e^{\pi i u^t\Omega u+\pi i u^t\de_1} \left(2\pi i\, u\,\theta_{m'}(\tau',b^tu),\grad\theta_{m'}(\tau',b^tu)\right).
\]

\smallskip
We now want to determine the boundary vanishing of theta gradients at a generic point of the boundary stratum $T_\sigma\subset\overline{\cA}_g$ for a basic cone as given in \eqref{eq:basiccone}, of torus rank $r$. 

To go from $F_m$ to $\wtF_m$, we need to take out the generic vanishing along each boundary divisor, as obtained from the $\ep_1=1$ case in the partial compactification. To read off the boundary vanishing orders in the generalized Fourier-Jacobi expansion of $F_m$ above, we think of each $a_i a_i^t\in\Sym^2(\ZZ^r)\subset\Sym^2(\ZZ^g)$ as a symmetric matrix of rank 1 (with in fact only the top left $r\times r$ block nonzero). Since the cone $\sigma$ is basic, the set of matrices $a_i a_i^t$ can be completed to an integral basis of $\Sym^2(\ZZ^r)$, which allows us to write the top left block $\Omega$ of the period matrix $\tau$ as 
\[
 \Omega=\Omega_0+\sum_{i=1}^d t_i a_i a_i^t,
\]
where $t_i\in\CC$, and $\Omega_0$ is a matrix that is the linear combination of the added basis vectors of $\Sym^2(\ZZ^r)$: that is, we complete the set $a_1a_1^t,\ldots,a_da_d^t$ to a basis of $\Sym^2(\ZZ^r)$ by taking matrices $C_{d+1},\ldots,C_{r(r+1)/2}$, and then $\Omega_0$ is some linear combination
$$
 \Omega_0=\sum_{j=d+1}^{r(r+1)/2}s_j C_j
$$
with some $s_j\in \CC$ (so in particular $\Omega_0$ is not required to lie in $\HH_r$, only $\Omega$ is). Near 
%\Sam{edits here} 
a boundary stratum of $\overline{\cA}_g(8)$, use as local coordinates $\tau'\in\HH_{g-r}$, $b$, 
$$
 q_i\coloneqq e^{2\pi i t_i/8}\quad(1\le i\le d)\,,
 %,\qquad p_j\coloneqq e^{2\pi i s_j/8}\quad(d<j\le N).
$$
and the remaining torus coordinates $e^{2\pi i s_j/8}$. Then the limit value of the theta gradient at a point of the boundary stratum $T_\sigma$ is given by setting $q_1=\cdots=q_d=0$, so that
\[
 e^{\pi i u^t\Omega u+\pi i u^t\de_1} =e^{\pi i u^t\Omega_0u+\pi i u^t\de_1} \prod_{i=1}^d q_i^{\,4(a_i\cdot u)^2}.
\]
(For a related discussion concerning Fourier expansions and the vanishing of gradients on boundary strata we refer the reader to \cite[Rem.~6.5]{GHSurvey}, where the non-matroidal codimension 5 cone in $\overline{\cA}_5$ is worked out in detail, from such a viewpoint.) 

The generic boundary vanishing of each theta gradient $F_m$ on a boundary stratum in $\overline{\cA}_g(8)$ that is a preimage of $T_\sigma$ is obtained by considering the adjusted theta gradient $\wtF_m$, which differs by dividing by the local normal coordinate $q_i$ for each irreducible boundary component $D_i\subset\partial\overline{\cA}_g(8)$ that contains this stratum, where $F_m$ vanishes identically. Such a boundary component is given by local equation $q_i=0$ as above; recall that we have determined above that $F_m$ vanishes identically on the standard boundary component if and only if $\ep_1=1$, and in general from \cite{GHclass} we see that $\wtF_m$ differs from $F_m$ by twisting by $\mathcal O(- \sum_{i:\,a_i\cdot\ep_1\text{ odd}}D_i)$, so that 
\[
 \wtF_m= F_m\cdot \prod_{i:\,a_i\cdot\ep_1\text{ odd}}q_i^{-1}.
\]
We claim that the set of indices $u$ in the Fourier series for $\wtF_m$ where each $q_i$ appears with power zero is equal to 
\begin{equation}\label{eq:indices}
 M_\sigma(\ep)\coloneqq  \left\{u\in\ZZ^r+\frac{\ep_1}{2}\ \middle|
 \begin{array}{ll}
 a_i\cdot u=0&\text{if }a_i\cdot\ep_1\text{ is even},\\
 a_i\cdot u=\pm\frac12&\text{if }a_i\cdot\ep_1\text{ is odd},
 \end{array}
 \text{ for all }i\right\}. 
\end{equation}
Indeed, let $\eta_i\in\{0,1\}$ be the scalar product $a_i\cdot\ep_1$ modulo~$2$. For $u\in\ZZ^r+\ep_1/2$ we then have
$$
 a_i\cdot u\in\ZZ+\frac{\eta_i}{2},\qquad 4(a_i\cdot u)^2-\eta_i
 \in\ZZ_{\ge0}.
$$
Dividing out the generic boundary vanishing multiplies the summand indexed by $u$ by the product $\prod_iq_i^{-\eta_i}$, yielding the monomial
$$
 \prod_{i=1}^d q_i^{\,4(a_i\cdot u)^2-\eta_i}.
$$
The powers of each $q_i$ vanish here precisely when $a_i\cdot u=0$ whenever $\eta_i=0$, and $a_i\cdot u=\pm1/2$ whenever $\eta_i=1$, which yields \eqref{eq:indices}.

From \eqref{eq:indices} it then follows that the restriction of $\wtF_m$ to the stratum $T_\sigma$ is given by the sum of terms in the expansion with the following indices:
\begin{equation}\label{eq:leading}
 \wtF_m|_{T_\sigma}=\sum_{u\in M_\sigma(\ep)}c_u  \left(2\pi i\, u\,\theta_{m'}(\tau',b^tu), \grad\theta_{m'}(\tau',b^tu)\right),
\end{equation}
where $c_u\coloneqq e^{\pi i u^t\Omega_0u+\pi i u^t\de_1}$ is a certain nowhere vanishing factor.

For the case when $\ep_1$ is the zero characteristic, the set $M_\sigma(\ep)$ is given by the conditions $a_i\cdot u=0$ for all $i$. However, the matrix formed by vectors $a_i$ must have rank $r$, the torus rank of the stratum, so then $M_\sigma(\ep)=\{0\}$, and there is only one term in the sum above.

For the standard cone $\sigma_r=\langle x_1^2,\ldots,x_r^2\rangle$, if $\ep_1$ is the zero characteristic, then 
\begin{equation}
 \wtF_m|_{T_{\sigma_r}}=(0,\ldots,0,\grad\theta_{m'}(\tau',0))\,.
\end{equation}
Thus its vanishing locus is a union of a number of components of the preimage of $I^{(g-r)}$ under the map to $\cA_g^*$. In general, in \eqref{eq:leading}, the contributions of $u$ and $-u$ agree.

\section{The boundary equations on the partial boundary}
In this section we discuss the vanishing theta gradient loci over the partial toroidal compactification. We note that, contrary to the claim of \cite{GHclass}, the zero locus of $\wtF_m|_{\partial\cA_g'(4,8)}$ may (and for $g\ge 4$, in fact does) have irreducible components beyond those given by $\partial Z_m'$, as we will see below. We first summarize the result of the explicit computations in the previous section, which corrects the mistake in \cite{GHclass} discussed in \Cref{rem:error} above.

\begin{lem}\label[lem]{lem:Fmrankone}
In the coordinates of \eqref{eq:rank1}, the scheme-theoretic zero locus of the restriction of the $\wtF_m$ to the standard irreducible component of the partial toroidal boundary of $\cA_g'(8)$ is given by the equations
\begin{equation}
 \begin{cases}
  (\grad\theta_{m'}(\tau',0)),&\ep_1=0,\\
  (\theta_{m'}(\tau',b/2),\grad\theta_{m'}(\tau',b/2)),  &\ep_1=1.
 \end{cases}
\end{equation}
\end{lem}
\begin{proof}
These formulas follow from \eqref{eq:rank-one-epsilon-one} and \eqref{eq:rank1}, where we note that for $\ep_1=0$, the first coordinate $F_{m,1}$ vanishes to order $4$ in the coordinate $q_8$, as was correctly computed in \cite[Prop.~12]{GSMhighmult} but misidentified with the wrong partial derivative of the semiabelic theta divisor in \cite{GHclass}.
\end{proof}

\begin{lem}\label[lem]{lem:nodeform}
Assume that $I^{(g-1)}$ is pure of codimension $g-1$ (or empty). Then 
$$
\dim \left(\overline Z_m\cap\partial\cA_g'(8)\right)\le \frac{g(g-1)}2-1.
$$
\end{lem}

\begin{proof} 
Indeed, for $\ep_1=0$ the locus $\{\wtF_m=0\}$ restricted to $\cX_{g-1}/\pm1=\partial\cA_g'$ is the preimage of $I^{(g-1)}\subsetneq\cA_{g-1}\subsetneq\cA_g^*$, which by inductive assumption has dimension
$$
 \left(\frac{g(g-1)}2-(g-1)\right)+(g-1) =\frac{g(g-1)}2,
$$
and thus is of codimension $g$ in the total space $\cA_g'$ (and this is precisely the mistake in \cite{GHclass}, where it was claimed that $\overline{I^{(g)}}=\cup_m\{\wtF_m=0\}$ for any $g\le 5$). However, within this locus the points of the boundary $\partial Z_m$ are given by the additional equation $\theta_{m'}(\tau',b)=0$. By \eqref{eq:rank1}, $q_8^{-4}F_{m,1}$ is holomorphic (and will be used in our construction of the vector $H_m$ below), and vanishes on $Z_m$ for $q_8\ne0$, hence also vanishes on its closure. The restriction of $q_8^{-4}F_{m,1}$ to the boundary $q_8=0$ is $c\,\theta_{m'}(\tau',b)$ for some nonzero constant $c$, giving the additional equation on $\partial Z_m'$. For each fixed $\tau'$, the condition for the value of this theta function to vanish further lowers the dimension by one.

For $\ep_1=1$, the vanishing of $\theta_{m'}$ and $\grad\theta_{m'}$ at $(\tau',b/2)$ are the equations of the universal locus of singularities of theta divisors, which has codimension $g$ within $\cX_{g-1}$, by \cite[Thm.~(2.4)]{CvdG}. 
\end{proof}
To eventually prove the reducedness of $\tilde Z_m$ in \Cref{thm:reduced},
we define $g$-tuples of functions
$$
 H_m\coloneqq\begin{cases}
 (q_8^{-4}F_{m,1},F_{m,2},\ldots,F_{m,g}),&\ep_1=0,\\ q_8^{-1}F_m,&\ep_1=1.
 \end{cases}
$$
which for $q_8\ne 0$ are non-zero multiples of $F_m$, and thus define the same locus $Z_m$ away from the boundary given by equation $q_8=0$. The restrictions of these two functions to the boundary locus given by $q_8=0$ in the two cases of $\ep_1$ give the loci given by conditions
\begin{equation}\label{eq:rank-one-zero}
 \grad\theta_{m'}(\tau',0)=0,\qquad \theta_{m'}(\tau',b)=0
\end{equation}
and
\begin{equation}\label{eq:rank-one-one}
 \theta_{m'}(\tau',b/2)=0,\qquad \grad\theta_{m'}(\tau',b/2)=0.
\end{equation}
Thus in particular assuming $\codim_{\cA_{g-1}} I^{(g-1)}=g-1$ shows that the zero loci of these functions, if non-empty, are of codimension $g$ within the partial boundary.

\section{The theta gradients for the rank two standard cone}\label{sec:rank-two}
We now deal with the extension of the theta gradients to the torus rank two boundary $\beta_2\subset\partial\overline{\cA}_g$, finally proving \Cref{lem:notallrank2} that remains to finish the proof of \Cref{thm:codimension}, which will then also be used to prove \Cref{thm:reduced}. 

We recall from \cite{GHsemi} that there are two torus rank two strata, one corresponding to the standard cone $\sigma_2$, where the toric part of the semiabelic variety is $\PP^1\times\PP^1$, and the other corresponding to the case of the toric part of the semiabelic variety being two copies of $\PP^2$. The stratum $T_{\sigma_2}\subset\overline{\cA}_g$ has codimension two, while the other stratum is of codimension 3. 

We will denote by $N_0^{(g)}\subset\cA_g$ the Andreotti-Mayer divisor, that is the locus of ppav whose theta divisor is singular, and will denote $\cU_g\coloneqq \cA_g\setminus N_0^{(g)}$ the locus of ppav with a smooth theta divisor. We recall that the blowdown map to the Satake compactification restricts to $\pi:\beta_2\to\cA_{g-2}$.

\begin{lem}\label{lem:notallrank2}
For $g\ge4$, assume that $I^{(g-2)}$ is empty or has codimension $g-2$. Every irreducible component of $\overline Z_m\cap\beta_2$ whose image in $\cA_{g-2}$ has codimension at most one, has dimension at most $g(g+1)/2-g-2$.
\end{lem}

\begin{proof}
We first work with the standard torus rank two stratum $\sigma_2=\langle x_1^2,x_2^2\rangle$. Then for $\ep_1=(0,0)$ \eqref{eq:leading} gives the equation $\grad\theta_{m'}(0)=0$ , which shows that the image of $\overline Z_m\cap\beta_2$ in this case is contained in $I^{(g-2)}$, which by assumption has codimension more than one in $\cA_{g-2}$.

For the cases of other values of $\ep_1$, we work separately with the locus over the general point of each component of $N_0^{(g-2)}$, and over a general point of $\cU_{g-2}$ (these are the only two relevant loci in $\cA_{g-2}$ of codimension at most one). Recall that at the general points of any irreducible component of $N_0^{(g-2)}$, the singular locus of the theta divisor is finite (see~\cite[Cor.~8.12]{CvdG08}; in fact on the theta-null there is generically a unique singular point, and on the other component there is generically a pair $\pm z$ of singular points).

For $\ep_1=(1,0)$, \eqref{eq:leading} gives the equations $\theta_{m'}(b_1/2)=\grad\theta_{m'}(b_1/2)=0$, (and symmetrically for $\ep_1=(0,1)$). The vanishing of the theta function and its gradient means that $b_1/2$ is a singular point of the theta divisor, and we thus must be over a generic point of a component of $N_0^{(g-2)}$, so there are finitely many choices of $b_1$. Then differentiating \eqref{eq:thetaexpansion} gives
\begin{equation}\label{eq:10}
\left.\frac{F_{m,2}}{q_1q_2^4}\right|_{q_1=q_2=0}=C\left(t\theta_{m'}(b_1/2+b_2)
-t^{-1}\theta_{m'}(b_1/2-b_2)\right),
\end{equation}
for some nonzero constant $C$, where $t\coloneqq\exp(\pi i \Omega_{12})$. Thus the vanishing of this not identically zero expression imposes a non-trivial condition on pairs $(b_2,t)$. Since $t\in\CC^*$ and $b_2\in A_{\tau'}$ is a point on a $(g-2)$-dimensional ppav, the dimension of the space of $(b_2,t)$ satisfying \eqref{eq:10} is equal to $g-2$. There are finitely many choices of $b_1$, and we must be over $N_0^{(g-2)}$, which is a divisor in $\cA_{g-2}$, obtaining the claimed dimension bound in this case.

For $\ep_1=(1,1)$, setting $u\coloneqq(b_1+b_2)/2$ and $v\coloneqq(b_1-b_2)/2$, equation \eqref{eq:leading} gives
\begin{equation}\label{eq:11}
 \theta_{m'}(u)=\theta_{m'}(v)=0,\qquad \lambda\grad\theta_{m'}(u) +\grad\theta_{m'}(v)=0,
\end{equation}
where $\lambda$ is some nonzero multiple of $t$. 

If the theta divisor $\Theta_{\tau'}$ is smooth, that is if $\tau'\in\cU_{g-2}$, the second equation in \eqref{eq:11} then implies that the images of the points $u$ and $v$ under the Gauss map are equal; since the Gauss map is a finite morphism (see eg.~\cite[Cor.~2(i)]{Ran}) of the smooth theta divisor $\Theta_{\tau'}\to\PP^{g-3}$, this equation imposes $g-3$ conditions on the pair $u$ and $v$, and then determines $\lambda$ uniquely. Thus for a fixed $\tau'\in\cU_{g-2}\subset\cA_{g-2}$, which accounts for $(g-2)(g-1)/2$ parameters, there are $g-3$ parameters for $u$, and then a $0$-dimensional space of choices for $v$ and $\lambda$, which gives precisely the claimed upper bound.

Over a general point of $N_0^{(g-2)}$, recall that every fiber of the Gauss map on the smooth locus of the theta divisor has dimension at most one. 
Indeed, the $z$-derivatives of the theta function, restricted to $\Theta_{\tau'}$, are sections of the line bundle $\cO_{\Theta_{\tau'}}(\Theta_{\tau'})$, and their common zero locus there is the singular locus  $\operatorname{Sing}\Theta_{\tau'}$. On the closure of the fiber of the Gauss map, all $z$-derivatives are by definition proportional, and thus if one derivative vanishes, all derivatives vanish. Thus the common zero locus of all $z$-derivatives has codimension one on the fiber of the Gauss map. However, since at a general point of either component of $N_0^{(g-2)}$, the singular locus of the theta divisor is finite, this implies that all fibers of the Gauss map must be at most curves. The space of pairs of smooth points $(u,v)$ of $\Theta_{\tau'}$ that satisfy \eqref{eq:11} therefore has dimension at most
$(g-3)+1=g-2$ (and $\lambda$ is determined uniquely). If one of $u,v$ is a singular point of $\Theta_{\tau'}$, then so is the other, since $\lambda\ne0$, and thus there are only finitely many such pairs, leaving only $\lambda$ free, and the dimension bound is even stronger.

We now work with the nonstandard torus rank two cone $\langle x_1^2,x_2^2,(x_1-x_2)^2\rangle$. Then \eqref{eq:indices} and \eqref{eq:leading} give $\theta_{m'}(s)=\grad\theta_{m'}(s)=0$ for $s=b_1/2$, $b_2/2$ or $(b_1+b_2)/2$ when $\ep_1\ne0$, see \cite[\S6]{GHsemi}. These are simply the conditions that $s$ is a singular point of the theta divisor $\Theta_{\tau'}$, which imposes $g-1$ conditions on the family. There is no analog of $t$ or $\lambda$ in this case, so this means that within this nonstandard boundary stratum, which has codimension 3 in the perfect cone toroidal compactification, we are considering a locus of codimension $g-1$. Altogether, this means that the intersection $\overline Z_m$ with this nonstandard torus rank two stratum, contained in $\beta_2$, has dimension $g(g+1)/2-(g-1)-3=g(g+1)/2-g-2$. As above, the case $\ep_1=(0,0)$ cannot happen, either.
\end{proof}

\section{Reducedness of the vanishing theta gradient loci}\label{sec:reducedness} 
\begin{proof}[Proof of \Cref{thm:reduced}]
By \Cref{thm:codimension}, the vanishing theta gradient locus $Z_m(8)\subset\cA_g(8)$, locally given by the $g$ components of the gradient, has codimension $g$ on a smooth manifold, and thus is a local complete intersection. Since a local complete intersection is Cohen-Macaulay, it suffices to prove that each irreducible component of each $Z_m(8)$ of is reduced. Indeed, then the union of all such components for all $m$ is reduced, and thus so is its scheme-theoretic image under the finite quotient map $\cA_g(8)\to\cA_g$. Moreover, $\widetilde Z_m\subset\HH_g$, being the preimage of $Z_m(8)$, is then also reduced.

We proceed by induction, noting that the result is known for genera $g\le 2$, where the locus is just empty. Assume now for some $g\ge 3$ that $Z_{m'}(8)$ is reduced for every odd characteristic $m'$ in genus $g-1$; we already know from \Cref{thm:codimension} that $Z_m(8)$ in genus $g$ is pure of codimension $g$. Let $Z(8)\subset\cA_g(8)$ be an irreducible component of $Z_m(8)$, and let $Z\subset I^{(g)}$ be its image, which is also an irreducible component since the map is finite. By \Cref{lem:rank-one-access} we know that $\partial Z'(8)\ne\varnothing$ (for $g\ge 3$, this is also clear for $I^{(3)}=\Sym^3\cA_1$), and thus in particular $\dim\partial Z'=\dim Z-1$.
We use the idea of the boundary argument given in \cite[\S4]{GHsemi} and \cite[Rem.~3.1 and proof of Thm.~10.1]{GHclass}, applied to the equations $H_m$ defining the scheme $Z_m(8)$ away from the boundary.

We will first show that, when restricted to the partial boundary on a level cover, each irreducible component of the zero scheme of $H_m|_{q_8=0}$ is reduced (we know that it is of pure codimension $g$, if nonempty). Indeed, for $\ep_1=0$, the genus $g-1$ characteristic $m'$ is odd, so for $g=3$ this case is empty, while for $g\ge 4$ \eqref{eq:rank-one-zero} is the equation of the universal (flat) family of theta divisors over $Z_{m'}$ (up to taking an \'etale cover under multiplication by 2); by induction $Z_{m'}$ is reduced, and the fibers are reduced theta divisors by \cite[Thm.~7.5(i)]{CvdG08}; hence the total space is reduced, and of codimension $g$ within $\partial\cA_g'$.

If $\ep_1=1$, \eqref{eq:rank-one-one} gives the defining equation to be the theta function and all its $z'$-derivatives (evaluated at $b/2$, which is an \'etale local choice that does not influence reducedness). Thus the equation we get is the pullback of the  universal scheme of singular points of the universal theta divisor, under translation by a suitable two-torsion point and division by two on the abelian variety. This scheme is reduced, see \cite[Def.~3.1 and Thm.~8.11]{CvdG08}, and also of pure codimension $g$ within $\partial\cA_g'$ by \cite[Thm.~(2.4)]{CvdG}.

Thus any irreducible component of $\partial Z'$ is an irreducible component of the zero scheme of $H_m|_{q_8=0}$, which is of codimension $g$, and reduced within $\partial\cA_g'$.  At a general point of any such component, the zero scheme of $H_m|_{q_8=0}$, that is on the boundary, is smooth of codimension $g$ within the boundary. Thus the differentials of the $g$ coordinates of $H_m$ are linearly independent along the boundary, and thus also in a sufficiently small neighborhood of the boundary. Together with the differential $dq_8$ of the local coordinate that defines the boundary, these are then linearly independent in the tangent space of $\cA_g'$, and thus the zero scheme of $H_m$ is locally of codimension $g$, and transverse to the partial boundary. In particular, the irreducible component $Z(8)$ of $Z_m(8)$ (away from the boundary!) has a smooth point near the boundary, which proves that it is reduced.
\end{proof}

\end{document}